\documentclass[11pt,twoside,letterpaper]{article}
\usepackage[T1]{fontenc}
\usepackage{lmodern,amsmath,amssymb,amsthm}
\usepackage{microtype,fancyhdr}
\usepackage[textwidth=141mm,textheight=218mm,centering,headheight=15pt,headsep=7mm]{geometry}
\usepackage[hidelinks,pdfencoding=auto]{hyperref}
\newcommand{\PaperTitle}{Edge-Irregulators of Complete Graphs}
\newcommand{\AuthorName}{Ethan Z. Y. Luo}
\newcommand{\Affiliation}{BASIS Bilingual School Shenzhen}
\newcommand{\EmailAddress}{ethanzyluo@outlook.com}
\hypersetup{pdftitle={Edge-Irregulators of Complete Graphs},
 pdfsubject={Extremal graph theory},
 pdfkeywords={local irregularity, edge deletion, degree classes, integer partitions}}
\makeatletter
\renewcommand{\section}{\@startsection{section}{1}{\z@}%
 {-3.3ex plus -1ex minus -.2ex}{1.65ex plus .2ex}{\normalfont\large\bfseries}}
\renewcommand{\subsection}{\@startsection{subsection}{2}{\z@}%
 {-2.45ex plus -.8ex minus -.2ex}{1.1ex plus .2ex}{\normalfont\normalsize\bfseries}}
\makeatother
\newtheorem{theorem}{Theorem}
\newtheorem{lemma}[theorem]{Lemma}
\newtheorem{proposition}[theorem]{Proposition}
\newtheorem{corollary}[theorem]{Corollary}
\newcommand{\Ie}{\mathrm{I}_{\mathrm e}}
\newcommand{\vu}{\mathbf{u}}
\newcommand{\vz}{\mathbf{0}}
\newcommand{\ee}{\mathbf{e}}
\newcommand{\E}{\lvert E(H)\rvert}
\newcommand{\ceil}[1]{\left\lceil #1\right\rceil}
\newcommand{\abs}[1]{\lvert #1\rvert}
\newcommand{\doi}[2]{\href{https://doi.org/#1}{\texttt{\small #2}}}
\title{\PaperTitle}
\author{\AuthorName}
\date{}
\begin{document}
\thispagestyle{empty}
\begin{center}
 {\LARGE\bfseries \PaperTitle\par}
 \vspace{1em}
 {\large\strut\AuthorName\par}
 \vspace{.25em}
 {\small\strut\Affiliation\par}
 {\small\ttfamily\strut\expandafter\detokenize\expandafter{\EmailAddress}\par}
\end{center}
\medskip

\begin{quotation}\small
\noindent\textbf{Abstract.}
A graph is locally irregular if the ends of every edge have different
degrees. We determine the minimum number of edges that must be deleted
from $K_n$ to make it locally irregular. Bensmail et al. obtained this
number for triangular orders, and we extend their result to all $n$ by
studying the graph formed by the deleted edges. In this graph, the vertices
of the same degree are pairwise adjacent. Counting edges between groups
of degree classes gives a lower bound on the number of deletions. We show exactly when this
bound falls short by one edge and give an optimal construction for
every $n$.

We obtain a closed formula for a set of orders of natural density
$2/3$. For arbitrary $n$, we can compute the minimum in $O(n^{5/4})$
arithmetic operations. We also show that the maximum number of edges in a
locally irregular graph on $n$ vertices is
$n^2/2-(2n)^{3/2}/6+O(\sqrt n)$, where the order of the error term is the best
possible.


\end{quotation}

\section{Introduction}\label{sec:intro}

In a star with $k\ge2$ leaves, every edge joins a vertex of degree
one to a vertex of degree $k$. Such a graph is \emph{locally irregular},
meaning that adjacent vertices have different degrees. The star
illustrates how often a degree can occur, provided the vertices of
that degree form an independent set. In a dense graph, however,
each large independent set comes at a cost in missing edges. We study
the maximum number $M(n)$ of edges in a locally irregular graph on
$n$ vertices.

It is often easier to count the missing edges. Following Fioravantes,
Melissinos and Triommatis~\cite{FMT}, we call a set $S\subseteq E(G)$
an \emph{edge-irregulator} of $G$ if $G-S$ is locally irregular. We
write $\Ie(G)$ for the minimum size of such a set. Every graph on $n$
vertices can be obtained by deleting edges from $K_n$, so
\begin{equation}\label{eq:dual}
 M(n)=\binom n2-\Ie(K_n).
\end{equation}
Bensmail, Catherinot, Fioravantes, Marcille and Oijid~\cite{BCFMO}
determined $M(n)$ when $n$ is triangular. Write $T_k=k(k+1)/2$
for $k\ge0$. Their Lemma~4 and Theorem~16 give, for every $k\ge1$,
\begin{equation}\label{eq:previous}
 M(T_k)=\frac{k(k+1)(k-1)(3k+2)}{24},
 \qquad \Ie(K_{T_k})=\frac{k^3-k}{6}.
\end{equation}
For general $n$, they obtained the estimate $M(n)=n^2/2-O(n^{3/2})$.
They left the exact value of $\Ie(K_n)$ open for $n$ between consecutive
triangular numbers~\cite[Section~5]{BCFMO}. We determine it here.

\subsection{Triangular Numbers and Limitation}

Suppose that $s_i$ vertices have degree $n-i$. Since no two of them
are adjacent, each has at most $n-s_i$ neighbors. Thus $s_i\le i$.
These bounds suggest taking one vertex of degree $n-1$, two of degree
$n-2$, three of degree $n-3$, and so on. When $n=T_k$, the complete
multipartite graph with parts of sizes $1,\ldots,k$ has precisely this
degree sequence.

The difficulty appears as soon as there are vertices left over. Write
$n=T_k+t$, where $1\le t<k+1$. If we fill the first $k$ classes as
above, each vertex of degree $n-i$ has precisely $n-i$ possible
neighbors outside its class. It must be adjacent to all of them,
including the last $t$ vertices. These vertices would already have $T_k=n-t$ neighbors,
whereas the next degree in the sequence is only $n-k-1$. We must
therefore leave some of the first $k$ classes short of their maximum
size. The loss in the degree sum depends on which classes we choose.

\subsection{Our approach}

We work in the complement, where each degree class is a clique.
A vertex of degree $i-1$ in a class of size $s_i$ already has $s_i-1$
neighbors in that class. It needs exactly $i-s_i$ more. An edge between two classes meets one unit of demand in each,
so the choices we make for one class constrain the others.

In Section~\ref{sec:lower} we count the edges of a cut from both sides.
This gives a lower bound on the number of deletions in terms of a
minimum over integer sequences. In Sections~\ref{sec:realize}
and~\ref{sec:upper} we construct graphs attaining the bound, except
in a case where we prove that one further deletion is both necessary
and sufficient.

We evaluate the minimum explicitly for a set of orders of natural
density $2/3$ in Section~\ref{sec:closed}. The last two results give
a sharp estimate for $M(n)$ and a dynamic programming algorithm for
computing $\Ie(K_n)$ for any $n$.

\section{Notation and main result}\label{sec:main}

All graphs are finite, simple and undirected. Given $n\ge1$, choose $h$
so that $T_{h-1}<n\le T_h$, and put
\[
 t=n-T_{h-1},\qquad D=T_h-n=h-t.
\]
Thus $t$ counts the vertices left after we fill the first $h-1$ classes,
and $D$ counts the additional vertices needed to fill the next one.
In particular, $1\le t\le h$ and $0\le D\le h-1$.

In the graph of deleted edges, the degree corresponding to $n-i$ is
$i-1$. If the first $h-1$ classes were full and the last $t$ vertices
had degree $h-1$, the degree sum would be
\begin{equation}\label{eq:B}
 B=\sum_{i=1}^{h-1}i(i-1)+(h-1)t
   =\frac{(h-1)h(h-2)}{3}+(h-1)t .
\end{equation}
For the second equality, sum
$3i(i-1)=(i+1)i(i-1)-i(i-1)(i-2)$ over $i=1,\ldots,h-1$.

To measure the change from $B$, consider moving one vertex from the
class of degree $h-j-1$ to the class of degree $h-1$. The degree sum
increases by $j$. If we move $u_j$ vertices in this way for each $j$,
the total increase is $\sum_j ju_j$.

With this in mind, for a finitely supported sequence
$\vu=(u_j)_{j\ge1}$ of nonnegative integers, put
\begin{equation}\label{eq:def}
 U=\sum_{j\ge1}u_j,\quad q=\sum_{j\ge1}ju_j,\quad
 F(\vu)=(t+U)^2-ht-\sum_{j\ge1}u_j^2-q .
\end{equation}
We write $U(\vu)$ and $q(\vu)$ when comparing several sequences.
In Lemma~\ref{lem:cut} we shall see that every edge-irregulator gives
a sequence with $F(\vu)\ge0$. This leads us to consider the minimum
\begin{equation}\label{eq:q}
 q_0=\min\{q(\vu): F(\vu)\ge0\}.
\end{equation}
We call $\vu$ \emph{feasible} if $F(\vu)\ge0$. This inequality is
all we require in~\eqref{eq:q}. A feasible sequence need not come
from a graph, and it is this distinction that accounts for the extra
edge in our formula.

Let $\ee_j$ be the $j$th unit vector. Since $F(c\ee_1)=(2t-1)c-tD$,
we have $F(D\ee_1)=(t-1)D\ge0$. Thus $q_0\le D$, and no minimizing
sequence can have a positive entry beyond its $D$th coordinate.

\begin{theorem}\label{thm:main}
For every positive integer $n$,
\begin{equation}\label{eq:main}
 \Ie(K_n)=\ceil{\frac{B+q_0}{2}}+\varepsilon .
\end{equation}
The correction $\varepsilon$ equals one if and only if the following
three conditions hold.
\begin{enumerate}
\setlength{\itemsep}{0pt}\setlength{\parskip}{0pt}
\item[(i)] $B+q_0$ is even.
\item[(ii)] The unique minimizer in~\eqref{eq:q} is $q_0\ee_1$.
\item[(iii)] $F(q_0\ee_1)>0$.
\end{enumerate}
In all other cases $\varepsilon=0$.
\end{theorem}

For $n=T_h$ we have $D=q_0=0$ and $F(\vz)=0$, so we
recover~\eqref{eq:previous}. The extra deletion in~\eqref{eq:main}
is needed infinitely often. For instance, take $n=T_h-1$ with $h\ge4$
even. Then $D=1$ and $t=h-1$, so $F(\vz)=-t<0$ and
$F(\ee_1)=t-1>0$. The only sequence of weight one is $\ee_1$,
and $B+1$ is even. Hence all three conditions hold.

\section{The lower bound}\label{sec:lower}

Let $H$ be the spanning graph formed by the edges we delete from $K_n$,
and let $G=\overline H$ be the graph we keep. Since
$d_G(x)=n-1-d_H(x)$ for every vertex $x$, two vertices have the same
degree in $G$ precisely when they have the same degree in $H$. For
$G$ to be locally irregular, every such pair must be nonadjacent in $G$,
or equivalently adjacent in $H$.

We call $H$ \emph{admissible} if each of its degree classes induces a
clique. Thus $\Ie(K_n)$ is the minimum number of edges in an admissible
graph on $n$ vertices.

\subsection{Edges leaving a degree class}

For each $i\ge1$, let $C_i=\{x:d_H(x)=i-1\}$ and $s_i=\abs{C_i}$.
These are the same $s_i$ vertices that have degree $n-i$ in $G$.

Each vertex of $C_i$ has $s_i-1$ neighbors in its own class and
$i-s_i$ outside it. Thus $s_i\le i$. We call the number of edges
leaving $C_i$ its \emph{demand} and write
\begin{equation}\label{eq:demand}
 b_i=s_i(i-s_i).
\end{equation}
When $s_i=i$, we say that $C_i$ is \emph{full}. A full class forms a
component of $H$, since its demand is zero.

If we impose only $\sum_i s_i=n$ and $0\le s_i\le i$, the smallest
possible value of $\sum_i(i-1)s_i$ is $B$. Indeed, whenever $i<k$,
$s_i<i$ and $s_k>0$, we can move one vertex from class $k$ to class $i$
and reduce the sum by $k-i$. At a minimum the first $h-1$ classes are
therefore full and $s_h=t$. For $t<h$, this leaves $C_h$ with a
positive demand and no other class to meet it.

\subsection{Counting the edges of a cut}

Fix an admissible graph $H$. We call $C_1,\ldots,C_{h-1}$ the
\emph{lower classes}. Starting with $C_{h-1}$ and working downwards,
we record how many vertices each class lacks by setting
\[
 u_j=h-j-s_{h-j}\quad(1\le j<h),\qquad u_j=0\quad(j\ge h).
\]
We also need to account for vertices of degree greater than $h-1$.
Their total excess over $h-1$ is $v=\sum_{i>h}(i-h)s_i$.

The lower classes together contain $T_{h-1}-U$ vertices. We separate
them from the remaining $t+U$ vertices by putting
\[
 L=\bigcup_{i<h} C_i,\qquad W=\bigcup_{i\ge h} C_i,\qquad
 X=\abs W=n-(T_{h-1}-U)=t+U.
\]
For disjoint vertex sets $S,T$, let $e_H(S,T)$ count the edges with
one end in $S$ and the other in $T$.

\begin{lemma}[Cut identity]\label{lem:cut}
Let $\alpha$ be the number of unordered nonadjacent pairs in $W$, and
let $\beta$ count edges joining two distinct classes in $L$. Then
\begin{equation}\label{eq:cut}
 2\E=B+q+v,\qquad F(\vu)=v+2\alpha+2\beta .
\end{equation}
In particular, $F(\vu)\ge v\ge0$. If $v=0$, then
\begin{equation}\label{eq:balance}
 F(\vu)=\sum_{i<h}b_i-b_h=2\beta .
\end{equation}
\end{lemma}

\begin{proof}
The vertices in $W$ have degree sum $(h-1)X+v$. In the lower
classes, each of the $u_j$ missing vertices reduces the contribution
of $C_{h-j}$ by $h-j-1$ compared with a full class. Hence
\begin{align*}
 2\E
 &=\sum_{i<h}i(i-1)-\sum_{j<h}(h-j-1)u_j+(h-1)X+v\\
 &=B-(h-1)U+q+(h-1)(X-t)+v=B+q+v .
\end{align*}
We now count the edges crossing from $W$ to $L$. Each edge
inside $W$ contributes twice to the degree sum on that side of the cut.
There are $\binom X2-\alpha$ such edges, so
\[
 e_H(L,W)=(h-1)X+v-2\left(\binom X2-\alpha\right)
          =X(h-X)+v+2\alpha .
\]
Counting from $L$ gives a second expression for the same quantity.
The sum of the demands of the lower classes counts each edge of the
cut once and each edge between distinct lower classes twice. Hence
\[
 e_H(L,W)+2\beta=\sum_{i<h}b_i
   =\sum_{j<h}u_j(h-j-u_j)=hU-q-\sum_j u_j^2.
\]
Substituting our first count of $e_H(L,W)$ into the second and using
$X=t+U$, we obtain
\[
 v+2\alpha+2\beta
 =hU-q-\sum_j u_j^2-X(h-X)
 =(t+U)^2-ht-\sum_j u_j^2-q=F(\vu).
\]
Finally, if $v=0$, no vertex has degree greater than $h-1$. Thus
$W=C_h$ is a clique, $\alpha=0$ and $e_H(L,W)=b_h$.
This gives~\eqref{eq:balance}.
\end{proof}

\subsection{The obstruction to equality}

\begin{proof}[Proof of the lower bound in Theorem~\ref{thm:main}]
Fix an admissible graph $H$. Lemma~\ref{lem:cut} gives
$F(\vu)\ge0$ for its sequence of deficits. Thus $q\ge q_0$,
and since $v\ge0$ we obtain
\begin{equation}\label{eq:preliminary}
 2\E=B+q+v\ge B+q_0,\qquad
 \E\ge\ceil{\frac{B+q_0}{2}} .
\end{equation}
This proves the lower bound when $\varepsilon=0$.

Now suppose that $\varepsilon=1$ and that $H$ attains the rounded
bound in~\eqref{eq:preliminary}. By condition~(i), $B+q_0$ is even,
so rounding has no effect. Subtracting $B+q_0$ from the degree sum gives
\[
 0=2\E-(B+q_0)=(q-q_0)+v.
\]
Both summands are nonnegative, so $q=q_0$ and $v=0$. The sequence
of deficits of $H$ is therefore a minimizer in~\eqref{eq:q}.
Condition~(ii) forces it to be $q_0\ee_1$.

Only $C_{h-1}$ can now fall short of its full size among the lower
classes. Since $v=0$, all the remaining $t+U=t+q_0$ vertices belong
to $C_h$. In other words,
\[
 s_i=i\quad(i\le h-2),\qquad s_{h-1}=h-1-q_0,\qquad
 s_h=t+q_0,\qquad s_i=0\quad(i>h).
\]
Every edge joining distinct classes must now join $C_{h-1}$ to $C_h$.
Counting these edges from either end gives
\[
 b_{h-1}=e_H(C_{h-1},C_h)=b_h.
\]
But then~\eqref{eq:balance} gives $F(q_0\ee_1)=b_{h-1}-b_h=0$,
contrary to condition~(iii). Hence $H$ must have at least
$\ceil{(B+q_0)/2}+1$ edges.
\end{proof}

\section{Realizing the degree classes}\label{sec:realize}

So far we have started with a graph and used its degree classes to
bound its size. To prove that the bound is sharp, we need to go in
the opposite direction. Given integers $s_i$ with $0\le s_i\le i$ and
$\sum_i s_i=n$, we call the sizes \emph{realizable} if an admissible
graph has exactly $s_i$ vertices of degree $i-1$ for each $i$.

We can begin by forming disjoint cliques of sizes $s_i$. It remains
to join the cliques so that each vertex has the right degree. The
first part of the next lemma lets us choose the number of edges
between each pair of cliques before deciding where their ends will go.
It is a special case of the criterion of
Czabarka et al.~\cite[Theorem~9 of the preprint]{CDEM} for joint degree
matrices. Such a matrix records the number of edges between each pair of
degree classes. Here, the entry on the diagonal for degree $i-1$ is
fixed at $\binom{s_i}{2}$, and we can treat the possible isolated vertex
separately. We include the short argument, since we shall use the
construction in Section~\ref{sec:upper}.

\begin{lemma}[Realization criterion]\label{lem:realize}
The sizes are realizable if and only if there are integers $e_{ik}=e_{ki}$
for $i\ne k$ satisfying
\begin{equation}\label{eq:counts}
 0\le e_{ik}\le s_i s_k,\qquad \sum_{k\ne i}e_{ik}=b_i .
\end{equation}
If $\min(b_i,b_k)\le s_i s_k$ for every $i\ne k$, realizability is
equivalent to
\begin{equation}\label{eq:pair}
 \sum_i b_i\ \text{even},\qquad 2\max_i b_i\le \sum_i b_i .
\end{equation}
\end{lemma}

\begin{proof}
In any realization let $e_{ik}$ count the edges joining $C_i$ to
$C_k$. There are only $s_i s_k$ possible pairs of endpoints, and the
edges leaving $C_i$ must meet its demand $b_i$. This gives~\eqref{eq:counts}.
Each edge between classes contributes to two different demands.
Their sum is therefore even, and no one demand can exceed the sum
of all the others. This proves the necessity of~\eqref{eq:pair} as well.

Conversely, suppose that we have counts satisfying~\eqref{eq:counts}.
Start with disjoint cliques $C_i$ of sizes $s_i$ and, for each $i<k$,
choose any $e_{ik}$ of the $s_i s_k$ possible edges between them.
In a nonempty clique $C_i$, the average number of neighbors a
vertex has outside the clique is now $b_i/s_i=i-s_i$. The difficulty
is that individual vertices may have more or fewer neighbors than
this average.

Call the number of neighbors outside a vertex's own clique its
\emph{external degree}. Among the finitely many choices of edges,
choose one that minimizes the sum of the squares of the external
degrees. Suppose the external degrees in $C_i$ vary, and let $x,y$
attain the largest and smallest values $a,b$, respectively.
Then $a-b\ge2$. Otherwise, the average would lie strictly between
the consecutive integers $b$ and $b+1$.

As $a>b$, some neighbor $z$ of $x$ outside $C_i$ is not adjacent
to $y$. Replace $xz$ by $yz$. The two edges join the same pair of
cliques, so the replacement preserves all the counts $e_{ik}$.
It also leaves the degree of $z$ unchanged. The sum of squares
decreases by
\[
 a^2+b^2-(a-1)^2-(b+1)^2=2(a-b-1)>0.
\]
This contradicts our choice. Each vertex in $C_i$ therefore has degree
$(s_i-1)+(i-s_i)=i-1$, as required.

We next show how to find the counts $e_{ik}$ under the hypotheses
of the second assertion. Think of each class $C_i$ as supplying $b_i$
ends of edges. We must pair these ends so that each pair comes from
two distinct classes.

We argue by induction on the number $m=\frac12\sum_i b_i$ of pairs.
If $m=0$, take all counts to be zero. Otherwise, by~\eqref{eq:pair},
each demand is at most $m$ and at least two are positive. Pair one
end from each of two classes with the largest demands. At most, two
demands could have equaled $m$, and we have reduced each of them by
one. The remaining demands sum up to $2(m-1)$ and none exceeds $m-1$,
so we can pair the remaining ends by induction.

Adding back one pair between the two chosen classes gives counts
$e_{ik}=e_{ki}$ with the required sums. Each count is at most
$\min(b_i,b_k)$, which by hypothesis is at most $s_i s_k$. We have
thus obtained~\eqref{eq:counts}, and the first part of the proof
gives the desired graph.
\end{proof}

\subsection{When the largest degree is at most \texorpdfstring{$h-1$}{h-1}}

Most of our constructions use only the classes $C_1,\ldots,C_h$.
Given $\vu$ with $U\le D$ and $q\le h-1$, put the $U$ vertices
missing from the lower classes into $C_h$. This gives
\begin{equation}\label{eq:sizes}
 s_{h-j}=h-j-u_j\quad(1\le j<h),\qquad s_h=t+U,\qquad s_i=0\quad(i>h).
\end{equation}
These sizes sum to $n$ and satisfy $0\le s_i\le i$. Indeed,
$t+U\le t+D=h$, and whenever $u_j>0$ we have
$j+u_j-1\le ju_j\le q\le h-1$. Hence $j<h$ and $u_j\le h-j$.

Write $A$ for the demand of $C_h$ and $L_j$ for that of $C_{h-j}$.
We single out $C_{h-1}$ because, under the hypotheses of the next
lemma, its demand is largest among the lower classes. Let $R$ denote
the total demand of the other lower classes. Thus,
\[
 A=(t+U)(h-t-U),\qquad L_j=u_j(h-j-u_j)\quad(1\le j<h),
 \qquad R=\sum_{2\le j<h}L_j .
\]
Substituting in~\eqref{eq:def} gives $F(\vu)=L_1+R-A$.
In a realization,~\eqref{eq:balance} tells us that $F(\vu)/2$ counts
the edges joining different lower classes. Each such edge has at least
one end outside $C_{h-1}$, so there can be at most $R$ of them.
The next lemma shows when this observation suffices.

\begin{lemma}\label{lem:test}
Let $h\ge2$, $U\le D$, $q\le h-1$ and $u_1\ge u_j$ for every $j\ge2$.
The sizes in~\eqref{eq:sizes} are realizable if and only if
\begin{equation}\label{eq:test}
 F(\vu)\ \text{is even}\qquad\text{and}\qquad 0\le F(\vu)\le 2R .
\end{equation}
\end{lemma}

\begin{proof}
We check the hypothesis $\min(b_i,b_k)\le s_i s_k$ in
Lemma~\ref{lem:realize}. For $C_{h-j}$ and $C_h$ we have
$L_j=u_js_{h-j}\le s_hs_{h-j}$, since $u_j\le U\le s_h$.
For two lower classes $C_{h-j},C_{h-k}$ with $1\le j<k<h$, we
may assume that both demands are positive. Then $u_j,u_k\ge1$, so
\[
 h-1\ge q\ge ju_j+ku_k\ge u_j+u_k+k-1.
\]
It follows that $u_j\le h-k-u_k=s_{h-k}$, which gives
$L_j\le s_{h-j}s_{h-k}$.

It remains to check the two conditions in~\eqref{eq:pair}.
Among the lower classes, $C_{h-1}$ has the largest demand. Indeed,
for $2\le j<h$ we have $u_1\ge u_j$ and $u_1+u_j\le U\le h-1$, so
\[
 L_1-L_j=(u_1-u_j)(h-1-u_1-u_j)+(j-1)u_j\ge0.
\]
Thus, we only need to compare $A$ and $L_1$ with the sum of the
remaining demands in each case. Since $F(\vu)=L_1+R-A$, we have
\[
 \begin{aligned}
 A   &\le L_1+R &&\Longleftrightarrow& F(\vu)&\ge0,\\
 L_1 &\le A+R   &&\Longleftrightarrow& F(\vu)&\le2R.
 \end{aligned}
\]
Finally, the sum of all demands is $A+L_1+R=2A+F(\vu)$.
It is even precisely when $F(\vu)$ is even, proving~\eqref{eq:test}.
\end{proof}

\section{Attaining the lower bound}\label{sec:upper}

Our first choice for the class sizes is to take a minimizer
of~\eqref{eq:q} and use~\eqref{eq:sizes}. By definition, the minimizer satisfies
$F\ge0$. Lemma~\ref{lem:test} also requires $F$ to be even and at
most $2R$. We shall see how to adjust the
sizes when either requirement fails.

Two observations will be useful. First, $a^2\equiv a\pmod2$ for every
integer $a$, and each summand $i(i-1)$ in~\eqref{eq:B} is even. Hence,
\begin{equation}\label{eq:par}
 F(\vu)\equiv t+U-ht-U-q\equiv B+q\pmod 2.
\end{equation}
Second, every minimizer of~\eqref{eq:q} is weakly decreasing.
Indeed, if $j<k$ and $u_j<u_k$, interchanging these entries leaves
$U$ and $\sum_i u_i^2$ unchanged. It decreases $q$ by
$(k-j)(u_k-u_j)$ and increases $F$ by the same amount. The new
sequence would still be feasible and would have a smaller weight.

\subsection{The case \texorpdfstring{$D\ge3$}{D at least 3}}
\begin{proposition}\label{prop:main}
If $D\ge3$, there is an admissible graph with
$\ceil{(B+q_0)/2}+\varepsilon$ edges.
\end{proposition}

\begin{proof}
Choose a minimizer $\vu$ of~\eqref{eq:q} with the smallest possible
$U$, which breaks ties in an effective way. Since
$q_0-U=\sum_{j\ge2}(j-1)u_j$, the only sequence of weight $q_0$ with
$U=q_0$ is $q_0\ee_1$. Any other minimizer would have a smaller $U$.
Thus, we choose $q_0\ee_1$ precisely when it is the unique minimizer.

Put
\[
 c=u_1,\qquad r=\sum_{j\ge2}u_j,\qquad y=t+r,\qquad F=F(\vu).
\]
The minimality of $q_0$ gives an upper bound on $F$. Since $D\ge3$,
both $F(\vz)=-tD$ and $F(\ee_1)=(2-D)t-1$ are negative. Hence
$q_0\ge2$. The entries of $\vu$ are weakly decreasing, so $c>0$.
Reducing $c$ by one gives a sequence of weight $q_0-1$, which must
be infeasible. Using $U=c+r$, we find
\[
 0>F(\vu-\ee_1)=F-\bigl(2(t+U)-1\bigr)+(2c-1)+1=F-(2y-1).
\]
Since $F$ is a nonnegative integer, we obtain
\begin{equation}\label{eq:slack}
 0\le F\le 2y-2.
\end{equation}
We shall also use the implication
\begin{equation}\label{eq:room}
 t\ge2\quad\Longrightarrow\quad q_0\le D-1.
\end{equation}
Indeed, for $t\ge2$ we have
$F((D-1)\ee_1)=t(D-2)-(D-1)\ge D-3\ge0$.
Thus, $(D-1)\ee_1$ is feasible in~\eqref{eq:q} regardless of the
parity of $F((D-1)\ee_1)$. If $q_0=D$, then~\eqref{eq:room} forces $t=1$.
In that case $B\equiv h-1=D\pmod2$, so $F$ is even by~\eqref{eq:par}.

We now seek a sequence $\vu'$ to which Lemma~\ref{lem:test} applies.
We keep $U'=U\le q_0\le D$ throughout and write $q',F',R'$ for the
quantities associated with $\vu'$. The sizes in~\eqref{eq:sizes}
give $v=0$, so any realization has degree sum $B+q'$ by~\eqref{eq:cut}.
If $F$ is odd, then $B+q_0$ is odd and we must increase the weight by
one to account for rounding. If $F$ is even, the required increase
is $2\varepsilon$, since one extra edge contributes two to the degree sum.

\smallskip
\noindent\emph{Case 1. $r>0$.}
Since the entries are weakly decreasing, $r>0$ implies $u_2\ge1$.
Our minimizer differs from $q_0\ee_1$, so $\varepsilon=0$. The
demand of $C_{h-2}$ alone gives the lower bound on $R$ that we need.
Since $q_0=c+r+\sum_{j\ge2}(j-1)u_j\ge c+r+u_2$, we have
\[
 \begin{aligned}
 R&\ge L_2=u_2(h-2-u_2)\ge h-2-u_2\\
  &=y+D-2-r-u_2\ge y+D-2-q_0+c\ge y-1.
 \end{aligned}
\]
Together with~\eqref{eq:slack}, this gives $0\le F\le2R$.
If $F$ is even, we can therefore take $\vu'=\vu$.

Suppose that $F$ is odd. We have seen that $q_0=D$ would force $F$
to be even, so $q_0\le D-1$. The same estimate now gives $R\ge y$,
and hence $2R-F\ge2$. To increase the weight by one, let $\ell$
be the last index with $u_\ell>0$ and put
\[
 \vu'=\vu-\ee_\ell+\ee_{\ell+1}.
\]
Since $\ell\ge2$ and $u_{\ell+1}=0$, the entry $u'_1=c$ is still the
largest entry. Also $q'=q_0+1\le D\le h-1$. The change in $F$ is
\[
 \delta=F'-F=u_\ell^2-(u_\ell-1)^2-1-1=2u_\ell-3.
\]
This is odd and at least $-1$. As $F$ is positive and odd, $F'$ is
nonnegative and even. Neither $A$ nor $L_1$ have changed, so the
identity $F=L_1+R-A$ gives $R'-R=\delta$. It follows that
\[
 2R'-F'=2R-F+\delta\ge2-1=1.
\]
Thus, $\vu'$ satisfies Lemma~\ref{lem:test}.

\smallskip
\noindent\emph{Case 2. $r=0$.}
Now $\vu=c\ee_1$ with $c=q_0\ge2$, and $R=0$. If $F=0$, we can
again take $\vu'=\vu$. Suppose that $F>0$. Since $y=t$,
\eqref{eq:slack} gives $t\ge2$, and then~\eqref{eq:room} gives $c\le D-1$.

Here we need a second lower class with positive demand. Moving one
unit from the first coordinate to the $j$th increases the weight by
$j-1$. For odd $F$ we need an increase of one. For even $F$, the
uniqueness of $c\ee_1$ and the assumption $F>0$ give $\varepsilon=1$,
so we need an increase of two. Accordingly, put
\[
 j=\begin{cases}2&\text{if }F\text{ is odd},\\
                  3&\text{if }F\text{ is even},\end{cases}
 \qquad \vu'=(c-1)\ee_1+\ee_j.
\]
We have $q'=c+j-1\le D+1\le h-1$ and $u'_1=c-1\ge1=u'_j$.
Substituting these entries gives
\[
 R'=h-j-1,\qquad F'=F+2c-j-1.
\]
By our choice of $j$, $F'$ is even. It is nonnegative since
$2c-j-1\ge0$. Finally, $F\le2t-2$ and $D-c\ge1$, so
\[
 2R'-F'=2h-2c-j-1-F\ge2(D-c)-j+1\ge3-j\ge0.
\]
This verifies the last condition of Lemma~\ref{lem:test}.

In both cases, the lemma gives an admissible graph $H$. The weight
increased by one if $B+q_0$ was odd and by $2\varepsilon$ otherwise.
Since $v=0$, the number of edges is exactly
\[
 \E=\frac{B+q'}{2}=\ceil{\frac{B+q_0}{2}}+\varepsilon.
 \qedhere
\]
\end{proof}

\subsection{The cases \texorpdfstring{$D\in\{0,1,2\}$}{D = 0, 1, 2}}
\begin{proof}[Completion of the proof of Theorem~\ref{thm:main}]
For $D=0$, take the disjoint union of the cliques $K_1,\ldots,K_h$.
Its degree sum is $B$, as required.

Suppose $D=1$ or $2$. We can check the sequences of weight at most
$D$ directly. For $D=1$ we have $F(\vz)<0$ and $F(\ee_1)=t-1$.
For $D=2$, both $F(\vz)$ and $F(\ee_1)$ are negative, while
$F(2\ee_1)=2t-2$ and $F(\ee_2)=-2$. In either case $D\ee_1$ is
the unique minimizer and $F(D\ee_1)=D(t-1)$.

If $t=1$, omit $K_{h-1}$ from the disjoint union of $K_1,\ldots,K_h$.
This leaves $T_h-(h-1)=n$ vertices and gives $q=D$, $v=0$ and $F=0$.
Hence the bound is attained.

For $t\ge2$ we shall use one class above $C_h$. Keep
$C_1,\ldots,C_{h-2}$ full and distribute the remaining vertices among
$C_a,C_b,C_c$, where $a=h-1$, $b=h$ and $c=h+w$. By Lemma~\ref{lem:realize}
it suffices to specify their sizes and the numbers of edges between them.

\smallskip
\noindent\emph{Case $D=1$.}
Here $F(\ee_1)=h-2>0$. If $h$ is odd, $B+1$ is odd
by~\eqref{eq:par}. If $h$ is even, $B+1$ is even and
$\varepsilon=1$. Taking $w=1$ in the first case and $w=2$ in the
second, we need a degree sum of $B+1+w$. Let $z=(h+w)/2$ and put
\[
 (s_a,s_b,s_c)=(h-2,h-1,1),\qquad
 (e_{ab},e_{ac},e_{bc})=(h-1-z,z-1,z).
\]
The sizes sum to $2h-2=n-T_{h-2}$. Each class receives exactly the
number of edges it needs, namely $h-2$, $h-1$ and $2z-1=h+w-1$,
respectively. By our choice of $w$, $z$ is an integer. Since $h\ge3$
and $w\le h-2$, we have $1\le z\le h-1$. Thus all counts are
nonnegative, with $e_{ab}\le(h-2)(h-1)$, $e_{ac}\le h-2$ and
$e_{bc}\le h-1$. This gives $q=1$ and $v=w$.

\smallskip
\noindent\emph{Case $D=2$.}
Now $F(2\ee_1)=2t-2$ is positive and even, so $\varepsilon=1$ and
the required degree sum is $B+4$. Take $w=1$ and put
\[
 (s_a,s_b,s_c)=(h-3,h-2,2),\qquad
 (e_{ab},e_{ac},e_{bc})=(h-4,h-2,h).
\]
The sizes sum to $2h-3=n-T_{h-2}$. Adding the counts at each class
gives $2h-6$, $2h-4$ and $2h-2$, respectively, exactly as required
by~\eqref{eq:demand}. Since $h\ge4$, all three counts are nonnegative
and bounded above by $(h-3)(h-2)$, $2(h-3)$ and $2(h-2)$, respectively.
Here $q=v=2$, and~\eqref{eq:cut} gives the degree sum $B+4$.
\end{proof}

\section{A closed form for \texorpdfstring{$D\le 2t$}{D at most 2t}}\label{sec:closed}

There is a simple way to evaluate~\eqref{eq:q} when $D\le2t$.
For each weight $q$, we compare the value of $F$ at $q\ee_1$ with
its value at every other sequence of that weight. Up to the first
feasible weight, $q\ee_1$ always gives the largest value. A sharp bound on the
difference also settles the uniqueness condition in Theorem~\ref{thm:main}.

\begin{theorem}\label{thm:closed}
Suppose $0\le D\le2t$. Set
\[
 r=\ceil{\frac{tD}{2t-1}},\qquad \Delta=(2t-1)r-tD .
\]
Then $q_0=r$. For $D\ge1$ we have $r=\lfloor D/2\rfloor+1$. Moreover,
\begin{equation}\label{eq:closed}
 \Ie(K_n)=\ceil{\frac{B+r}{2}}+
 \begin{cases}
 1 & \text{if $\Delta$ is even and $0<\Delta<2(t-r+2)$},\\
 0 & \text{otherwise}.
 \end{cases}
\end{equation}
\end{theorem}

\begin{proof}
For $D=0$ we have $r=\Delta=0$, and Theorem~\ref{thm:main} gives
the result. Assume $1\le D\le2t$. To locate $r$, write
\[
 \frac{tD}{2t-1}=\frac D2+\frac{D}{2(2t-1)}.
\]
If $D$ is even, the second term lies in $(0,1]$. If $D$ is odd, then
$D\le2t-1$ and the term lies in $(0,1/2]$. In both cases taking the
ceiling gives $r=\lfloor D/2\rfloor+1\le t+1$.

Since $F(q\ee_1)=(2t-1)q-tD$, the first feasible sequence of this
form is $r\ee_1$. To rule out smaller weights, fix a sequence $\vu$
of weight $q$. The identity $U^2-\sum_j u_j^2=2\sum_{i<j}u_i u_j$ gives
\begin{equation}\label{eq:comparison}
 F(\vu)=F(q\ee_1)+2\left(\sum_{i<j}u_i u_j-t(q-U)\right).
\end{equation}
Suppose $\vu\ne q\ee_1$. Then
$q-U=\sum_{j\ge2}(j-1)u_j\ge1$, so $1\le U\le q-1$.
Whenever $u_j>0$, we have $\sum_{i<j}u_i\le U-u_j\le U-1$.
Grouping the products by their second index, we obtain
\[
 \sum_{i<j}u_i u_j
 =\sum_{j\ge2}u_j\sum_{i<j}u_i
 \le (U-1)\sum_{j\ge2}u_j
 \le (q-2)(q-U).
\]
The last inequality uses $U-1\le q-2$ and
$\sum_{j\ge2}u_j\le q-U$. When $q\le r$, we have
$t-q+2\ge1$. Substituting in~\eqref{eq:comparison} gives
\begin{equation}\label{eq:gap}
 F(\vu)\le F(q\ee_1)-2(t-q+2)(q-U)
          \le F(q\ee_1)-2(t-q+2).
\end{equation}
Thus $q\ee_1$ gives the largest value of $F$ for every $q\le r$.
This value is negative for $q<r$ and equals $\Delta\ge0$ for $q=r$.
It follows that $q_0=r$.

Although $r\ee_1$ uniquely maximizes $F$ at weight $r$, another
sequence could still have $F\ge0$. The bound in~\eqref{eq:gap}
tells us exactly when this happens. For $r\ge2$, take
$\vu=(r-2)\ee_1+\ee_2$. Here $U=r-1$ and
$\sum_{i<j}u_i u_j=r-2$, so equality holds throughout~\eqref{eq:gap}.
We have proved that
\[
 \max_{\substack{q(\vu)=r\\ \vu\ne r\ee_1}} F(\vu)
   =\Delta-2(t-r+2).
\]
Consequently $r\ee_1$ is the unique minimizer exactly when
$\Delta<2(t-r+2)$. At equality the second sequence is still feasible,
since its value of $F$ is zero. For $r=1$ the same test holds, as
$\ee_1$ is the only sequence of weight one and
$\Delta=t-1<2(t+1)$. Finally, by~\eqref{eq:par},
$\Delta=F(r\ee_1)\equiv B+r\pmod2$. Substituting these conditions
in Theorem~\ref{thm:main} gives~\eqref{eq:closed}.
\end{proof}

\begin{corollary}\label{cor:density}
The set of orders satisfying $0\le D\le2t$ has natural density $2/3$.
\end{corollary}
\begin{proof}
As $n$ runs from $T_{h-1}+1$ to $T_h$, the parameter $t$ runs from
$1$ to $h$. The condition $h-t\le2t$ selects
exactly the values $t\ge\lceil h/3\rceil$. There are
$h-\lceil h/3\rceil+1=2h/3+O(1)$ of these. Summing over $h\le H$
gives $(2/3)T_H+O(H)$ orders up to $T_H$. If $T_H\le N<T_{H+1}$,
there are at most $H$ further integers to consider. Thus the count up to
$N$ is $(2/3)N+O(\sqrt N)$, as claimed.
\end{proof}

\section{Asymptotic behavior}\label{sec:asym}

The minimum in~\eqref{eq:q} has little effect on the leading terms
of $M(n)$. Indeed, the bound $q_0\le D$ alone allows us to sharpen
the estimate of Bensmail et al.~\cite[Section~4.2 of the preprint]{BCFMO}.

\begin{corollary}\label{cor:asym}
As $n\to\infty$,
\begin{align}
 \Ie(K_n)&=\frac{(2n)^{3/2}}{6}-\frac n2+O(\sqrt n),\label{eq:asymI}\\
 M(n)&=\frac{n^2}{2}-\frac{(2n)^{3/2}}{6}+O(\sqrt n).\label{eq:asymM}
\end{align}
\end{corollary}

\begin{proof}
Put $x=\sqrt{2n}$. Since $h(h-1)<x^2\le h(h+1)$, we have
$\abs{x-h}<1$ and $h=O(\sqrt n)$. Theorem~\ref{thm:main} gives
\[
 0\le \Ie(K_n)-B/2\le q_0/2+3/2\le D/2+3/2=O(\sqrt n).
\]
It remains to estimate $B/2$. Substituting $t=h-D$ in~\eqref{eq:B}
and using $x^2=h^2+h-2D$, we can write
\begin{align}
 \frac B2
 &=\frac{h^3-h}{6}-\frac{(h-1)D}{2}\notag\\
 &=\frac{x^3}{6}-\frac n2+\frac h{12}
   -\frac{(x-h)^2(2x+h)}{12}.\label{eq:remainder}
\end{align}
To see the second equality, expand
$(x-h)^2(2x+h)=2x^3-3hx^2+h^3$ and replace $x^2$ by $h^2+h-2D$.
As $\abs{x-h}<1$, the last two terms in~\eqref{eq:remainder} are
$O(\sqrt n)$. This proves~\eqref{eq:asymI}. Subtracting from
$\binom n2$ cancels the linear term and gives~\eqref{eq:asymM}.

To see that the estimate is sharp, take $n=T_h$. Then $\Ie(K_n)=B/2$ and
$x-h=h/(x+h)\to1/2$. Since $x/h\to1$, equation~\eqref{eq:remainder}
gives
\[
 \lim_{h\to\infty}
 \frac{\Ie(K_{T_h})-(2T_h)^{3/2}/6+T_h/2}{h}
 =\frac1{12}-\frac{(1/2)^2\cdot3}{12}=\frac1{48}.
\]
As $h/\sqrt{T_h}\to\sqrt2$, the error in~\eqref{eq:asymI} cannot be
$o(\sqrt n)$. The same holds for~\eqref{eq:asymM}, since the two
errors have opposite signs and equal absolute values by~\eqref{eq:dual}.
\end{proof}

\section{Computing the minimum by integer partitions}\label{sec:algorithm}

Bensmail et al.~\cite[Theorem~5 of the preprint]{BCFMO} gave an
algorithm that computes $\Ie(G)$ in time $2^{O(\tau^4)}n^{O(1)}$,
where $\tau$ is the minimum size of a vertex cover of $G$. A vertex
cover of $K_n$ can omit at most one vertex, since any two omitted
vertices would leave the edge between them uncovered. Thus $\tau=n-1$,
and this running time bound gives no polynomial guarantee for complete
graphs.

For a complete graph the integer $n$ alone specifies the input.
This lets us compute $\Ie(K_n)$ directly from the formula in
Theorem~\ref{thm:main}. The distinction between computing the minimum
and listing the deleted edges matters here. By~\eqref{eq:asymI},
even an optimal list has $\Theta(n^{3/2})$ entries.

\begin{proposition}\label{prop:algorithm}
Given $n$, the value of $\Ie(K_n)$ can be computed in $O(n^{5/4})$ arithmetic
operations using $O(n)$ integers of $O(\log(n+1))$ bits each.
\end{proposition}

\begin{proof}
Fix $q$ and $U$. The only term in~\eqref{eq:def} that still depends
on the choice of $\vu$ is $-\sum_j u_j^2$. We therefore seek the
smallest possible sum of squares for each pair $(q,U)$. Since every
minimizer in~\eqref{eq:q} is weakly decreasing, we may restrict our
search to such sequences.

For $0\le U\le q\le D$, let $C(q,U)$ be the minimum of $\sum_j u_j^2$ on weakly decreasing sequences with weight $q$ and sum $U$. Set
$C(0,0)=0$ and use $+\infty$ whenever there is no such sequence,
including when $U>q$. For $q>0$, we claim that
\begin{equation}\label{eq:rec}
 C(q,U)=\min_{\substack{1\le a\le U\\ T_a\le q}}
 \bigl\{C(q-T_a,U-a)+2U-a\bigr\}.
\end{equation}
To see where the triangular numbers in this recurrence come from,
draw the partition with $u_j$ cells in row $j$, aligned on the left.
Column $k$ has height $a_k=\abs{\{j:u_j\ge k\}}$. Its cells lie in
rows $1,\ldots,a_k$, so their total contribution to the weight is
$1+\cdots+a_k=T_{a_k}$. Reading the diagram by columns gives
\[
 U=\sum_k a_k,\qquad q=\sum_k T_{a_k},\qquad
 \sum_j u_j^2=\sum_k(2k-1)a_k.
\]
For the last equality, give each cell in column $k$ the value $2k-1$.
The values in row $j$ then sum up to $1+3+\cdots+(2u_j-1)=u_j^2$.

The positive column heights form a weakly decreasing list, and we
recover the rows from it by $u_j=\abs{\{k:a_k\ge j\}}$. We may in fact
minimize over all ordered lists of positive heights the two given
sums. If $a_i<a_j$ for some $i<j$, interchanging these heights preserves
both sums and reduces the objective by $2(j-i)(a_j-a_i)$. Hence, every
optimal list is already weakly decreasing.

We can now choose the first height $a$ without placing a restriction on
the next height. Removing the first column leaves $U-a$ cells of total
weight $q-T_a$. When we put it back, its own contribution to the sum
of squares is $a$, and each of the remaining $U-a$ cells moves one
column to the right, increasing its value by two. The increase is
$a+2(U-a)=2U-a$, which proves~\eqref{eq:rec}.

Evaluate the table in increasing order of $q$. At each weight, check
whether some $U\le q$ satisfies
\[
 (t+U)^2-ht-C(q,U)-q\ge0.
\]
The first weight that passes this test is $q_0$. The same row of the
table settles uniqueness. If the inequality holds for some $U<q_0$,
we have found a minimizer other than $q_0\ee_1$. Otherwise, every
minimizer has $U=q_0$, which forces $\vu=q_0\ee_1$. We can now
read off $\varepsilon$ from Theorem~\ref{thm:main}.

\smallskip
\noindent\emph{Running time.}
There are at most $(D+1)(D+2)/2$ entries. Since $T_a\le q\le D$,
we test at most $\lfloor\sqrt{2D}\rfloor$ positive values of $a$
per entry. The table takes $O((D+1)^{5/2})$ arithmetic operations
and $O((D+1)^2)$ space. We can find $h$ in $O(h)$ additions, and
$D<h$ with $(h-1)^2\le2T_{h-1}<2n$. This gives the stated bounds.
Every finite entry is at most $U^2$, and all other integers used are
polynomially bounded in $n$. A flag suffices for an impossible entry.
\end{proof}

\paragraph{Recovering a minimizing sequence.}
For each finite entry with $q>0$, store one choice of $a$ attaining
the minimum in~\eqref{eq:rec}. At weight $q_0$, choose the smallest
feasible $U$ and follow the stored choices back to $(0,0)$. This gives
the column heights $a_k$ in order. By the interchange argument above,
they are weakly decreasing. Reading off the row lengths recovers a
minimizer with the least possible $U$, just as required in
Section~\ref{sec:upper}. We can therefore also recover the class sizes
used in the construction.

\clearpage
\section{Concluding remarks}\label{sec:conclusion}

For every $n$, Theorem~\ref{thm:main} gives the maximum number of
edges in a locally irregular graph on $n$ vertices. Our proof also
constructs a graph attaining this maximum. Bensmail et
al.~\cite[Section~5]{BCFMO} raised the further problem of describing
all graphs that attain it.

For triangular orders the proof already gives a complete description.
If $n=T_h$, equality forces $q=v=0$ in~\eqref{eq:cut}. All classes
$C_1,\ldots,C_h$ are full, so the deleted edges form the disjoint
union of $K_1,\ldots,K_h$. Taking the complement recovers the complete
multipartite graph with parts of sizes $1,\ldots,h$, unique up to
isomorphism. For other orders, Lemma~\ref{lem:cut} restricts the
possible class sizes. A full description must also account for the
different ways of placing edges between classes.

Finding a closed formula for $\Ie(K_n)$ when $D>2t$ remains an open problem. The
restriction in Theorem~\ref{thm:closed} enters the proof at
\eqref{eq:gap}. As long as $q\le t+1$, the factor $t-q+2$ is positive
and makes $q\ee_1$ the unique maximizer of $F$. At larger weights this
factor can vanish or become negative, so the same comparison no
longer settles the minimum or its uniqueness.

\end{document}